\documentclass[reqno, 11pt]{amsart}

\usepackage[utf8]{inputenc}
\usepackage[T1]{fontenc}
\usepackage[margin=1.in]{geometry}
\usepackage{amsmath,amssymb,amsthm,mathtools}
\usepackage{mathrsfs}
\usepackage[shortlabels]{enumitem}
\usepackage{microtype,needspace}
\usepackage[dvipsnames]{xcolor}
\usepackage[
  colorlinks=true,
  linkcolor=cMaroon,
  citecolor=ForestGreen,
  urlcolor=NavyBlue,
  pdftitle={On well-quasi-ordering, self-minors and the number of minor types of countable graphs},
  pdfauthor={Max Pitz}
]{hyperref}
\usepackage[capitalize,nameinlink]{cleveref}

\definecolor{cMaroon}{HTML}{93152a}
\newcommand{\defn}[1]{{\color{cMaroon}{\emph{#1}}}}

\numberwithin{equation}{section}

\theoremstyle{plain}
\newtheorem{mainresult}{Theorem}
\newtheorem{maincorollary}[mainresult]{Corollary}
\newtheorem{theorem}{Theorem}[section]
\newtheorem{proposition}[theorem]{Proposition}
\newtheorem{lemma}[theorem]{Lemma}

\crefname{mainresult}{Theorem}{Theorems}
\Crefname{mainresult}{Theorem}{Theorems}
\crefname{maincorollary}{Corollary}{Corollaries}
\Crefname{maincorollary}{Corollary}{Corollaries}

\newcommand{\N}{\mathbb{N}}
\newcommand{\mle}{\preceq}
\newcommand{\nmle}{\npreceq}
\newcommand{\mlt}{\prec}
\newcommand{\mgt}{\succ}
\newcommand{\CH}{\mathsf{CH}}
\newcommand{\Ccl}{\mathscr{C}}
\newcommand{\Rcl}{\mathscr{R}}
\newcommand{\Qcl}{\mathscr{Q}}

\newcommand{\Kinf}{K_{\aleph_0}}
\newcommand{\cantor}{2^{\mathbb N}}
\newcommand{\cont}{2^{\aleph_0}}

\title[On well-quasi-ordering and self-minors of countable graphs]{On well-quasi-ordering, self-minors and\\
the number of minor types of countable graphs}
\author{Max Pitz}
\address{University of Hamburg, Department of Mathematics, Bundesstra\ss e 55 (Geomatikum), 20146 Hamburg, Germany}
\email{max.pitz@uni-hamburg.de}

\begin{document}

\begin{abstract}
We prove that the countable graphs are well-quasi-ordered by minors if
and only if every countably infinite graph is a proper minor of itself,
which establishes the equivalence of a conjecture of Thomas and a
conjecture of Seymour. If Thomas's conjecture fails, there is even a
perfect antichain of connected countable graphs, each of which admits
only the identity as a self-minor model.

Two graphs have the same minor type if each is a minor of the other.
If Thomas's conjecture holds, there are exactly $\aleph_1$ minor types
of countable graphs, and every perfect set of countable graphs contains
a perfect subset whose members all have the same minor type. In answer
to a question of Georgakopoulos, we show that there are $\cont$ minor
types of countable graphs if and only if the Continuum Hypothesis holds
or Thomas's conjecture fails.

Using Thomas's theorem on graphs of bounded tree-width, we also show
that for every $k\ge1$ there are exactly $\aleph_1$ minor types of
countable graphs of tree-width at most~$k$ and that every infinite graph
of finite tree-width is a proper minor of itself, regardless of its
cardinality.
\end{abstract}

\maketitle

\section{Introduction}

Thomas~\cite[(10.3)]{Thomas1989} conjectured that the countable graphs
are well-quasi-ordered by minors, i.e.\ that in every sequence
$G_0,G_1,\ldots$ of countable graphs some $G_i$ is a minor of some $G_j$
with $i<j$. Seymour conjectured that every countably infinite graph is a
proper minor of itself. It is well-known that both conjectures fail for
uncountable graphs: Thomas~\cite{Thomas1988} constructed a sequence
$G_0,G_1,\ldots$ of graphs of size continuum in which no $G_i$ is a minor
of a $G_j$ with $i<j$, and Simon (see~\cite[\S4]{Thomas1988}) improved
this to an infinite antichain. Komj\'ath~\cite{Komjath1995} found an
antichain of $2^\kappa$ graphs of size $\kappa$ for every uncountable
cardinal~$\kappa$. Komj\'ath's construction was later
simplified by Pitz~\cite{Pitz2023}. 
Based on Thomas's graphs, Oporowski~\cite{Oporowski} constructed a graph of size
continuum that is not a proper minor of itself, and Krill~\cite{Krill}
found such graphs of every uncountable size.

For countable graphs, however, both conjectures remain open.
Diestel~\cite[p.~404]{Diestel} suggests that they may be related.
In this paper, we show that they are equivalent and further relate them
to a question of Georgakopoulos about the number of countable graphs up
to mutual minor containment.

We write $G\mle H$ if $G$ is a minor of $H$. A \defn{model} of $G$ in $H$
assigns to every vertex $v$ of $G$ a nonempty, connected and possibly
infinite vertex set $B_v$ in $H$, its \defn{branch set}, so that the
branch sets are pairwise disjoint and $B_u$ and $B_v$ are joined by an
edge whenever $uv\in E(G)$. A model of $G$ in itself is a
\defn{self-model}. Following Diestel~\cite{Diestel}, we call a self-model
\defn{proper} if it does not arise from an automorphism of $G$, that is,
if it is not of the form $B_v=\{\varphi(v)\}$ for any automorphism
$\varphi$ of $G$, and we say that $G$ is a \defn{proper minor of itself}
if it admits a proper self-model. For example, contracting one edge of a
double ray gives a proper self-minor, although no proper subgraph of the
double ray contains the double ray as a minor. Finally, we call $G$
\defn{minor-rigid} if its only self-model is given by $B_v=\{v\}$
for all $v$.

Two graphs $G$ and $H$ are \defn{minor-twins} if $G\mle H$ and
$H\mle G$. The equivalence classes of this relation are the
\defn{minor types}. We write $\Ccl$ for the class of countable graphs.

We identify graphs on $\N$ with points of the Polish space $2^{[\N]^2}$
equipped with the product topology.\footnote{Graph
theorists may want to think of $2^{[\N]^2}$ as the end space of a locally finite
tree. Let $T$ be the rooted tree in which every node on level~$n$ has
$2^{n+1}$ children, labelled by the subsets of $\{0,\ldots,n\}$. This
tree underlies the folklore tree-based construction of a universal
countable graph, see for example~\cite[first proof of
Theorem~14.1.1]{PitzBook}. A graph $G$ on $\N$ corresponds to the (unique) rooted
ray of $T$ that moves from level~$n$ to the child labelled by the set of
neighbours of $n+1$ in $\{0,\ldots,n\}$. This is a bijection between $2^{[\N]^2}$
and the rooted rays of $T$, i.e.\ the ends of $T$. It is a
homeomorphism, since in both spaces the sets obtained by fixing
$G[\{0,\ldots,n\}]$ form a base. In particular, $2^{[\N]^2}$ is compact and
metrizable~\cite[Section~12.2]{PitzBook}, and therefore separable and
completely metrizable, i.e.\ Polish.} A \defn{perfect set} of graphs in a
class $\Qcl$ is a nonempty closed subset of $2^{[\N]^2}$ without isolated
points all of whose elements lie in $\Qcl$. Such a set has size $\cont$,
as it contains a Cantor set~\cite[Theorem~6.2]{Kechris1995}.

The following is the main result of this note.

\begin{mainresult}\label{thm:main}
The following statements are equivalent.
\begin{enumerate}[label=\textup{(\roman*)},leftmargin=2.2em]
\item\label{it:wqo} The countable graphs are well-quasi-ordered by minors.
\item\label{it:chain} There is no infinite strictly descending chain of countable graphs under minors.
\item\label{it:anti} There is no infinite antichain of countable graphs under minors.
\item\label{it:self} Every countably infinite graph is a proper minor of itself.
\item\label{it:rigid} There is no perfect antichain of connected minor-rigid countable graphs.
\item\label{it:perfect} Every perfect set of countable graphs contains a perfect subset of pairwise minor-twins.
\end{enumerate}
If these statements hold, there are exactly $\aleph_1$ minor types of
countable graphs, and if they fail, there are $\cont$.
\end{mainresult}

Georgakopoulos~\cite[Problem~12.5]{Georgakopoulos2025} asked whether there
are $\cont$ countable graphs no two of which are minor-twins.
\cref{thm:main} gives the following answer.

\begin{maincorollary}\label{cor:answer}
There are $\cont$ minor types of countable graphs if and only if the
Continuum Hypothesis holds or Thomas's conjecture fails.
\end{maincorollary}

So under Thomas's conjecture, Georgakopoulos's question amounts to the
Continuum Hypothesis ($\CH$). Even under $\CH$, when there are $\cont$
minor types whether or not Thomas's conjecture holds, the existence of a
perfect set of pairwise non-twins still distinguishes the two alternatives
of Theorem~\ref{thm:main}.

\subsection*{Rayless graphs and bounded tree-width}
A \defn{ray} is a one-way infinite path, and a graph is \defn{rayless}
if it contains no ray. For the class $\Rcl$ of countable rayless graphs,
Georgakopoulos~\cite[Theorems~1.3 and~10.1]{Georgakopoulos2025} proved the
equivalence of~\ref{it:wqo}--\ref{it:anti} by induction on the rank of
a rayless graph. His Theorem~1.3 adds a fourth equivalent statement, namely
that for every $\alpha<\omega_1$ there are $\aleph_0$ minor types of
countable rayless graphs of rank~$\alpha$. In particular, if these
statements hold, there are exactly $\aleph_1$ minor types of countable
rayless graphs. Our argument gives a short proof of both the equivalence
of~\ref{it:wqo}--\ref{it:anti} and this overall count.

\begin{mainresult}\label{thm:variants}
Statements \ref{it:wqo}, \ref{it:chain}, \ref{it:anti} and \ref{it:perfect}
of \cref{thm:main} are equivalent within $\Rcl$. In $\Rcl$ there are exactly $\aleph_1$
minor types if these statements hold and $\cont$ if they fail.
In the latter case the class contains a perfect antichain.
\end{mainresult}

Thus there are $\cont$ minor types of countable rayless graphs if and
only if $\CH$ holds or the countable rayless graphs fail to be
well-quasi-ordered by minors. We omit~\ref{it:self} and~\ref{it:rigid}
because Georgakopoulos~\cite[Corollary~4.7]{Georgakopoulos2025} proved
that every infinite rayless graph is a proper minor of itself. Hence
both statements hold in $\Rcl$, so the equivalence of either of them
with~\ref{it:wqo} would already imply that the countable rayless graphs
are well-quasi-ordered by minors, which remains open.

A negative answer to Problem~12.5 would imply Thomas's conjecture and
hence the well-quasi-ordering of the countable rayless graphs. By
Georgakopoulos~\cite[Theorem~3.1]{Georgakopoulos2025}, even the
better-quasi-ordering of the finite graphs would follow.

For countable trees, Krill and Pitz~\cite{KrillPitz2024} proved that there
are exactly $\aleph_1$ types up to mutual topological minor containment.
Since every topological minor is a minor, and since their lower
bound~\cite[Lemmas~2.1 and~2.2]{KrillPitz2024} also applies to minors, the
countable trees have exactly $\aleph_1$ minor types as well.

We write $\Ccl_{\le k}$ for the class of countable graphs of tree-width
at most~$k$. For each fixed $k$ the graphs of tree-width
at most~$k$ exclude a sufficiently large finite grid as a minor, so by
a theorem of Thomas~\cite[(1.4)]{Thomas1989} they are well-quasi-ordered
by minors, irrespective of their cardinality.

\begin{maincorollary}\label{cor:treewidth}
For every $k\ge1$, statements \ref{it:wqo}--\ref{it:perfect} of
\cref{thm:main} hold within $\Ccl_{\le k}$, and there are exactly
$\aleph_1$ minor types of countable graphs of tree-width at most~$k$.
Every infinite graph of finite tree-width is a proper minor of itself.
\end{maincorollary}

\subsection*{About the proof}
The main new idea of the paper lies in Section~\ref{sec:graph}, where we
prove \ref{it:anti}$\Rightarrow$\ref{it:chain} by turning a strictly
descending chain into an infinite antichain. After passing to a tail and
adding three universal vertices to each graph, we obtain a strictly
descending chain $D_0\mgt D_1\mgt D_2\mgt\cdots$ of connected graphs, and
we find a single connected rayless graph $R$ that is incomparable with
every $D_i$ with $i\ge1$. The graphs
\[
           D_1\sqcup R,\quad D_2\sqcup 2R,\quad D_3\sqcup 3R,\quad\ldots
\]
then form an antichain, because for the $i$th graph to be a minor of the
$j$th, the first components require $i\ge j$ while the copies of $R$
require $i\le j$. The point is that $R$ cannot contain two disjoint
models of itself. If the $D_i$ are rayless, we simply take $R$ to be a
countable rayless tree of higher rank than $D_1$. 
If each $D_i$ contains a ray, then $D_i\nmle R$ is automatic, and to find
a rayless graph $R$ with $R\nmle D_1$ we use a theorem of Pitz, Real and
Schaut~\cite{PitzRealSchaut}, which asserts that any countable graph
containing all countable rayless graphs as minors already contains $\Kinf$
as a minor. We include a short proof in Section~\ref{sec:graph}.
The converse implication \ref{it:chain}$\Rightarrow$\ref{it:anti} is
easy, and by Ramsey's theorem \ref{it:wqo} holds if and only if both
\ref{it:chain} and~\ref{it:anti} hold, so \ref{it:wqo}--\ref{it:anti}
are equivalent.

In Section~\ref{sec:self} we prove
\ref{it:chain}$\Rightarrow$\ref{it:self}$\Rightarrow$\ref{it:rigid}$\Rightarrow$\ref{it:anti}.
Both constructions there are simple and attach new leaves to the
vertices of a graph. By themselves, however, they only place Seymour's
conjecture between \ref{it:chain} and~\ref{it:anti}, and so it is the
implication \ref{it:anti}$\Rightarrow$\ref{it:chain} of
Section~\ref{sec:graph} that makes all three equivalent.
If a countably infinite graph $G$ is not a proper
minor of itself, then attaching two new leaves at each of the first $n$
vertices of $G$ and three at every other vertex gives graphs
$G_0\mgt G_1\mgt\cdots$, a strictly descending chain.
To see why Seymour's conjecture implies Thomas's, suppose that Thomas's
conjecture fails. By Ramsey's theorem we then have either an infinite
antichain or an infinite strictly descending chain, and in the latter
case Proposition~\ref{prop:chain} turns the chain into an infinite
antichain. Just as Oporowski built his counterexample from Simon's
antichain, we now use a construction of Krill~\cite[\S4]{Krill} to
obtain a minor-rigid graph from our antichain. Attaching one new leaf
at one of two prescribed vertices for each $n$, according to the $n$th
digit of $x\in\cantor$, then gives a perfect antichain of such graphs.

Finally, in Section~\ref{sec:count} we use descriptive set theory to count
minor types. There are always at least $\aleph_1$ of them, as witnessed by
rayless trees of different ranks. Well-quasi-ordering alone gives no better
upper bound than $\cont$, since every well-order is a well-quasi-order. But
by coding countable graphs as points of a Polish space, we show that the
minor relation is also analytic,
and by a lemma of Camerlo, Marcone and
Motto Ros~\cite[Lemma~3.17]{CMMR2018}, an analytic well-quasi-order has at
most $\aleph_1$ equivalence classes. Together with a
partition theorem of Galvin, the lemma also gives the implication
\ref{it:wqo}$\Rightarrow$\ref{it:perfect}. Since \ref{it:perfect}
implies~\ref{it:rigid}, this completes the proof of the equivalences.

\section{Preliminaries}\label{sec:prelim}

All graphs in this paper are simple, and we include finite graphs among
the countable ones. We use $\N=\{0,1,\ldots\}$ and write $G\mlt H$ if
$G\mle H$ and $H\nmle G$. We shall use that a nonempty connected
graph which is a minor of a disjoint union is a minor of one of its
summands, that every countable graph is a subgraph of the countably
infinite clique~$\Kinf$, and that minors of rayless graphs are rayless,
since a model of a ray yields a ray by joining the successive edges
inside the branch sets.

The \defn{suspension} $S(G)$ of a graph $G$ is obtained from $G$ by
adding a new vertex $s_G$ adjacent to all its vertices. Both $\Ccl$ and
$\Rcl$ are closed under suspensions and countable disjoint unions. A
\defn{block} of a graph is a maximal connected subgraph without a
cutvertex, so that in particular a bridge with its endpoints is a block.
We shall use the following two lemmas of Oporowski.

\begin{lemma}[{\cite[Lemma~1]{Oporowski}}]
\label{lem:susp}
For graphs $G,H$, we have $G\mle H\iff S(G)\mle S(H)$.
\end{lemma}

\begin{lemma}[{\cite[Lemma~3]{Oporowski}}]\label{lem:trace}
Let $(B_v)_{v\in V(F)}$ be a model of a $2$-connected graph $F$ in $H$.
There is a block $K$ of $H$ such that $(B_v\cap V(K))_{v\in V(F)}$
is a model of $F$ in $K$.
\end{lemma}

\section{Descending chains and antichains}\label{sec:graph}

Throughout this section, let $\Qcl$ be $\Ccl$ or $\Rcl$ (we treat
$\Ccl_{\le k}$ at the end of Section~\ref{sec:count}). A sequence
$(G_i)_{i \in \N}$ in $\Qcl$ is \defn{bad} if $G_i\nmle G_j$ for all $i<j$. By
Ramsey's theorem, any bad sequence has a subsequence forming either a
strictly descending chain or an antichain, and we show that the existence
of either implies that of the other. The step from an antichain to a
descending chain is Proposition~\ref{prop:antichain}. The converse step is
Proposition~\ref{prop:chain}, and it needs the rank of rayless graphs
and a host theorem, which we discuss in between.

\subsection*{From an antichain to a descending chain}
The following easy correspondence has been observed before in related
settings (e.g.\ in Diestel~\cite[Lemma~6]{Diestel2001} and
Georgakopoulos~\cite[proof of Theorem~9.1 and Corollary~9.5]{Georgakopoulos2025}). 
We include the short proof for completeness.

\begin{proposition}\label{prop:antichain}
If $\Qcl$ contains an infinite antichain, then $\Qcl$ contains an
infinite strictly descending chain and a perfect antichain.
\end{proposition}

\begin{proof}
Every member of the antichain is nonempty, since the empty graph is a
minor of every graph. By suspending countably many of its members we
therefore obtain connected graphs $F_0,F_1,\ldots$ that each have an edge
and, by Lemma~\ref{lem:susp}, still form an antichain. We place their
disjoint union on $\N$, and for $A\subseteq\N$ we let $G_A\in\Qcl$ be the
graph obtained by deleting all edges of each $F_n$ with $n\notin A$,
keeping all vertices. Then
\[
                      G_A\mle G_B\quad\Longleftrightarrow\quad A\subseteq B .
\]
Indeed, if $G_A\mle G_B$, then each $F_n$ with $n\in A$ is a minor of
some nontrivial component $F_m$ of $G_B$, which implies $n=m\in B$. The
converse holds since $G_A$ is a subgraph of $G_B$ when $A\subseteq B$.

In particular, the tails of $\N$ give a strictly descending chain, while
the sets $A$ containing exactly one member of each pair $\{2n,2n+1\}$
give a perfect antichain. Indeed, these sets form a copy of Cantor space
$2^\N$, and the injection $A\mapsto G_A$ is continuous, as each edge
depends on at most one coordinate of $A$, so by compactness it is a
homeomorphism onto its image.
\end{proof}

\subsection*{Ranks of rayless graphs}
For a graph $R$ and $n\in\N$ we write $nR$ for the disjoint union of $n$
copies of $R$. We use Schmidt's rank of rayless
graphs~\cite{Schmidt1983}, see also Halin~\cite{Halin1998}. A graph has
\defn{rank}~$0$ if it is finite. For an ordinal $\alpha>0$, a graph $G$
that has no rank below $\alpha$ has rank~$\alpha$ if it has a finite set
$A$ of vertices, a \defn{reducing set}, such that every component of
$G-A$ has rank below~$\alpha$. Schmidt showed that a graph has a rank if
and only if it is rayless, and an induction on the rank shows that minors
of a rayless graph have at most its rank~\cite[Proposition~4.4]{Halin1998},
see also~\cite[Lemma~2.1]{KrillPitz2024}. A similar induction shows that
countable rayless graphs have countable rank.

\begin{lemma}\label{lem:trees}
For every ordinal $\alpha<\omega_1$ there is a countable rayless tree
$T_\alpha$ of rank~$\alpha$.
\end{lemma}

\begin{proof}
This is well known, see for example the proof of Lemma~2.2 in Krill and
Pitz~\cite{KrillPitz2024}, and we include the construction for
completeness. We proceed by induction on $\alpha$. Let $T_0$ be a single vertex, which
is also its root. For $\alpha>0$ we form $T_\alpha$ by joining a new
vertex $v$, its root, to the roots of $\aleph_0$ disjoint copies of
each $T_\beta$ with $\beta<\alpha$. Then $T_\alpha$ is a countable tree,
and deleting $v$ leaves only copies of trees $T_\beta$ with $\beta<\alpha$,
so $T_\alpha$ is rayless and has rank at most~$\alpha$. Conversely, let
$\gamma<\alpha$, and let $A$ be a finite set of vertices of $T_\alpha$.
Then $A$ avoids a copy of $T_\gamma$, and the component of $T_\alpha-A$
containing it has rank at least $\gamma$. So $T_\alpha$ does not have
rank~$\gamma$, and hence its rank is exactly~$\alpha$.
\end{proof}

\begin{lemma}\label{lem:rayless}
If $R$ is a nonempty connected rayless graph, then $2R\nmle R$.
\end{lemma}

\begin{proof}
This is clear if $R$ is finite, so let $R$ be infinite and suppose that
$2R\mle R$. As $R$ is connected, $R$ then contains disjoint connected
subgraphs $R_1$ and $R_1'$ that both have $R$ as a minor. Given $R_n'$
with $R\mle R_n'$, we have $2R\mle R\mle R_n'$, so $R_n'$ in turn
contains disjoint connected subgraphs $R_{n+1}$ and $R_{n+1}'$ that both
have $R$ as a minor. Keeping one copy and splitting the other in this
way, as Halin~\cite[(3)]{Halin1975} did, we obtain
infinitely many disjoint connected subgraphs $R_1,R_2,\ldots$ of $R$ that
each have $R$ as a minor. Since $R$ is infinite, its rank is positive, so
$R$ has a reducing set $A$. As $A$ is finite, it avoids some $R_n$,
which then lies in a component $C$ of $R-A$. Since $R\mle C$, the rank
of $R$ is at most that of $C$, which contradicts the choice of~$A$.
\end{proof}

\subsection*{A countable host for rayless graphs}
The next theorem, the countable minor case of the host theorem of Pitz,
Real and Schaut~\cite{PitzRealSchaut}, allows us to find a rayless graph
missing from a countable graph that contains no infinite clique minor.

\begin{theorem}[{Pitz,
Real and Schaut~\cite{PitzRealSchaut}}]\label{thm:host}
If a countable graph $H$ contains every countable
rayless graph as a minor, then $\Kinf\mle H$.
\end{theorem}
\begin{proof}
We give a short proof. We construct the branch sets of $\Kinf$ one at
a time, allowing the old ones to grow, and we require of the finite pieces chosen so far that they
can still be extended to accommodate \emph{any} countable rayless graph
joined completely to the clique. This requirement can be maintained,
because if every possible next step ruled out some graph, we could rule
out all next steps at once by taking a countable disjoint union.

For a graph $F$ we write $S^k(F)$ for the graph obtained from $F$ by
adding a $k$-clique on new vertices $s_0,\ldots,s_{k-1}$ and joining it
completely to $F$. A \defn{partial model} is a tuple
$(B_0,\ldots,B_{k-1})$ of finite branch sets in $H$ that form a model of
this clique, and we call it \defn{good} if for every countable rayless
graph $F$ some model $(D_v)$ of $S^k(F)$ in $H$ satisfies
$B_i\subseteq D_{s_i}$ for all $i<k$. The empty tuple is good by
hypothesis.

Now let $(B_0,\ldots,B_{k-1})$ be good, and let $\mathcal T$ be the set of
all partial models $\tau=(B'_0,\ldots,B'_k)$ with $B_i\subseteq B'_i$ for
$i<k$, which is countable since the $B'_i$ are finite and $H$ is
countable. Suppose for a contradiction that no $\tau\in\mathcal T$ is
good, choose for each $\tau$ a countable rayless graph $F_\tau$
witnessing this, and put
\[
                        U=\bigsqcup_{\tau\in\mathcal T} F_\tau .
\]
As $S(U)$ is again countable and rayless, the goodness of
$(B_0,\ldots,B_{k-1})$ gives a model $(D_v)$ of
$S^k(S(U))=S^{k+1}(U)$ with $B_i\subseteq D_{s_i}$ for all $i<k$, where
$s_k$ is the suspension vertex of $S(U)$.

We choose an edge of $H$ between each pair of the branch sets
$D_{s_0},\ldots,D_{s_k}$. Inside each $D_{s_i}$ we then take a nonempty
finite connected vertex set $B'_i$ that contains the endpoints there of
the chosen edges, and also $B_i$ if $i<k$, which is possible since
finitely many vertices and edges of a connected graph lie in a finite
connected subgraph. The resulting tuple $\tau=(B'_0,\ldots,B'_k)$ belongs
to $\mathcal T$, and restricting $(D_v)$ to the clique together with the
copy of $F_\tau$ in $U$ contradicts the choice of $F_\tau$.

Thus every good $k$-tuple extends to a good $(k+1)$-tuple. Starting with
the empty tuple, we iterate and take the increasing union in each
coordinate. Each of these unions is nonempty and connected. Any two of
them are disjoint, since they are disjoint at every common stage, and
they are joined by an edge from their first common stage on. Hence the
unions form the required model of $\Kinf$.
\end{proof}

\subsection*{From a descending chain to an antichain}
\begin{proposition}\label{prop:chain}
If $\Qcl$ contains an infinite strictly descending chain, then $\Qcl$
contains an infinite antichain.
\end{proposition}

\begin{proof}
Since minors of rayless graphs are rayless, every term after a rayless
term of the chain is rayless. Passing to a tail and suspending each term
three times, we therefore obtain by Lemma~\ref{lem:susp} a strictly
descending chain
\[
                      D_0\mgt D_1\mgt D_2\mgt\cdots
\]
of connected graphs containing triangles, which are either all rayless or
all contain a ray.

We now find a connected rayless graph $R$ that is incomparable with every
$D_i$ for $i\ge1$. If the $D_i$ are rayless, then $D_1$ has some
countable rank $\alpha$, and we take $R=T_{\alpha+1}$ from
Lemma~\ref{lem:trees}. Then $R\nmle D_i$ for all $i\ge1$, since
$D_i\mle D_1$ and minors do not increase the rank, and $D_i\nmle R$ since
$D_i$ contains a triangle.

If the $D_i$ contain rays, we use the first strict comparison to see that
$\Kinf\nmle D_1$, as otherwise $D_0\mle\Kinf\mle D_1$. Hence
Theorem~\ref{thm:host} gives a countable rayless graph omitted by $D_1$,
and we take its suspension as $R$. Again $R\nmle D_i$ for $i\ge1$, and
now $D_i\nmle R$ since $D_i$ contains a ray.

We claim that the graphs $A_i=D_i\sqcup iR$ with $i\ge1$ form an
antichain. Suppose that $A_i\mle A_j$. Since $D_i$ is connected and
incomparable with $R$, its model lies in $D_j$, which gives $i\ge j$.
Similarly, each copy of $R$ is modelled in a copy of $R$, and by
Lemma~\ref{lem:rayless} no two of them use the same copy.
Hence $i\le j$, and so $i=j$.
\end{proof}

\begin{proof}[Proof of the equivalence of~\ref{it:wqo}--\ref{it:anti}
within $\Qcl$]
Statement~\ref{it:wqo} implies~\ref{it:chain} and~\ref{it:anti}, and
conversely, by Ramsey's theorem, a bad sequence yields a failure
of~\ref{it:chain} or of~\ref{it:anti}. By
Propositions~\ref{prop:antichain} and~\ref{prop:chain}, each of these two
statements fails as soon as the other does. Hence all three statements
are equivalent.

If they fail, Proposition~\ref{prop:antichain} gives a perfect antichain
in $\Qcl$, so~\ref{it:perfect} fails and there are at least $\cont$
minor types. Since there are only $\cont$ countable graphs up to
isomorphism, there are then exactly $\cont$ minor types.
\end{proof}

\section{Self-minors and a perfect antichain}\label{sec:self}

In this section we prove the self-minor part of Theorem~\ref{thm:main},
that is, we show that
\[
  \ref{it:chain}\ \Longrightarrow\ \ref{it:self}\
  \Longrightarrow\ \ref{it:rigid}\ \Longrightarrow\ \ref{it:anti}.
\]
The middle implication is immediate, since a minor-rigid graph is not a
proper minor of itself. 
The proofs of the other two implications both attach new leaves to the vertices of a graph, but
in different ways. In the first, an automorphism may permute the vertices
at which the leaves sit, while in the second, the construction ensures
that each vertex stays in its own branch set.

\begin{proposition}\label{prop:leaves}
If an infinite graph $G$ has no proper self-model, there is an infinite
strictly descending chain of graphs under minors, each obtained from
$G$ by attaching two or three new leaves at each vertex.
\end{proposition}

\begin{proof}
Choose distinct vertices $v_0,v_1,\ldots$ of $G$. For each $n\in\N$ let
$G_n$ be obtained from $G$ by attaching two new leaves at each of
$v_0,\ldots,v_{n-1}$ and three at every other vertex of $G$. We claim that
\[
                      G_0\mgt G_1\mgt G_2\mgt\cdots.
\]
Each $G_{n+1}$ arises from $G_n$ by deleting a leaf, so $G_{n+1}\mle G_n$.

Conversely, suppose that for some $m>n$ we have a model of $G_n$ in $G_m$.
Each branch set of an old vertex
meets the old copy of $G$, since it must be adjacent to at least two
other branch sets. As all new vertices are leaves, intersecting these
branch sets with $G$ preserves connectivity and every required adjacency
between them.
By assumption, the resulting self-model of $G$ is given by an
automorphism $\varphi$, so every vertex of $G$ lies in one of these
branch sets. The branch set of a new leaf at $v$ therefore consists of a
single new leaf of $G_m$, which must sit at $\varphi(v)$, and distinct
new leaves at $v$ need distinct new leaves at $\varphi(v)$. Hence each of
the $m$ vertices with only two new leaves in $G_m$ is the image under
$\varphi$ of one of the $n$ vertices with only two new leaves in $G_n$,
and thus $m\le n$, a contradiction.
\end{proof}

\begin{proposition}\label{prop:rigid}
If the countable graphs contain an infinite antichain under minors,
there is a continuous map $x\mapsto H_x$ from $\cantor$ to the connected
graphs on $\N$ such that
\[
       H_x\mle H_y \quad\Longleftrightarrow\quad x=y ,
\]
and the only model of $H_x$ in itself is the identity.
\end{proposition}

\begin{proof}
We first construct a graph $R$ by the method of Krill~\cite[\S4, proof
of Theorem~1.12]{Krill}, for which we need a countably infinite antichain
of countably infinite $2$-connected graphs. The perfect antichain given
by Proposition~\ref{prop:antichain} consists of graphs on~$\N$, so it
contains a countably infinite antichain of countably infinite graphs.
Suspending each of them twice gives $2$-connected (infinite) graphs, which still
form an antichain by Lemma~\ref{lem:susp}.

Let $T$ be a countable tree in which each vertex has countably infinite
degree, and assign the graphs of this antichain bijectively to the nodes
of $T$, writing $K_t$ for the graph at $t$. We take disjoint copies of
the $K_t$, choose at each $t$ a bijection from the edges of $T$ incident
with $t$ to $V(K_t)$, and obtain $R$ by identifying, for every edge
$tt'$ of $T$, the two vertices assigned to it at its ends. Since each
identified vertex separates the two sides of the corresponding tree edge,
the $K_t$ are precisely the blocks of $R$, and every vertex lies in
exactly two of them. Krill's argument shows that $R$ is minor-rigid, and
it is the special case of the argument below in which no leaves are
attached. We now attach leaves to $R$ in continuum many ways so as to
obtain a perfect antichain of such graphs.

Now choose pairwise distinct vertices $a_0,b_0,a_1,b_1,\ldots$ of $R$.
For every $x\in\cantor$ let $H_x$ be the graph on
$V(R)\sqcup\{z_n:n\in\N\}$ that has all the edges of $R$ and in which
each $z_n$ is a leaf with neighbour
\[
       p_n(x)=
       \begin{cases}
          a_n & \text{if }x(n)=0,\\
          b_n & \text{if }x(n)=1.
       \end{cases}
\]

Suppose that $(B_v)$ is a model of $H_x$ in $H_y$. For each $t$ we
restrict the model to $K_t$ and apply Lemma~\ref{lem:trace}. The blocks
of $H_y$ are the graphs $K_s$ and the single edges at the leaves $z_m$,
and as the $K_s$ form an antichain, the block given by the lemma must be
$K_t$ itself. Hence for every $v\in V(R)$ the branch set $B_v$ meets both
blocks through $v$, and as $v$ separates them, $B_v$ contains $v$.

So every vertex of $R$ lies in its own branch set, and each $B_{z_n}$
consists of leaves $z_m$ and hence, as these are independent, is
a singleton $\{z_m\}$. Since the only neighbour of $z_m$ is $p_m(y)$,
which lies in $B_{p_m(y)}$, the required adjacency of $B_{z_n}$ to $B_{p_n(x)}$
implies $p_m(y)=p_n(x)$. As the vertices $a_0,b_0,a_1,b_1,\ldots$ are
pairwise distinct, this gives $m=n$ and $x(n)=y(n)$. Since this holds for
every $n$, we have $x=y$, and every vertex belongs to its own branch set,
so by disjointness the model is the identity.

Finally, we identify the common vertex set $V(R)\sqcup\{z_n:n\in\N\}$ of
the graphs $H_x$ with $\N$ once and for all. Since each edge decision
depends on at most one coordinate of $x$, the map $x\mapsto H_x$ is
continuous, and as it is injective on the compact space $\cantor$, its
image is a Cantor set.
\end{proof}

\begin{proof}[Proof of the equivalence of~\ref{it:wqo}--\ref{it:rigid}]
By Section~\ref{sec:graph}, statements \ref{it:wqo}--\ref{it:anti} are
equivalent. Since the graphs $G_n$ in Proposition~\ref{prop:leaves} are
countable whenever $G$ is, we have \ref{it:chain}$\Rightarrow$\ref{it:self}.
The implication \ref{it:self}$\Rightarrow$\ref{it:rigid} is immediate, and
Proposition~\ref{prop:rigid} gives~\ref{it:rigid}$\Rightarrow$\ref{it:anti}.
\end{proof}

\Needspace{9\baselineskip}
\section{Counting types in the well-quasi-ordered case}\label{sec:count}

Suppose now that $\Qcl$ is well-quasi-ordered, where $\Qcl$ is one of
$\Ccl$, $\Rcl$ and $\Ccl_{\le k}$ for some $k\ge1$. The last class is always
well-quasi-ordered by Thomas's theorem~\cite{Thomas1989}. As every
countable rayless tree belongs to all three classes and rayless
minor-twins have the same rank, the trees of Lemma~\ref{lem:trees}
give the lower bound of $\aleph_1$ in all three cases. For the upper bound we may ignore the
finite graphs, of which there are only countably many up to isomorphism.
The remaining assertions follow from a general lemma about analytic
well-quasi-orders, Lemma~\ref{lem:analyticwqo} below, once we know that
the minor relation is analytic. The lemma has two parts, one about
perfect sets and one about the number of classes, since under $\CH$ a
bound of $\aleph_1$ alone tells us nothing about perfect sets.

\subsection*{Coding minor models}
Let $X=2^{[\N]^2}$ be the space of all graphs on $\N$. This space is
\defn{Polish}, that is, separable and completely metrizable.

The \defn{Borel sets} form the smallest $\sigma$-algebra containing the
open sets, and a subset $A$ of a Polish space $Z$ is \defn{analytic} if
it is the projection of a Borel set $B\subseteq Z\times Y$ for some
Polish space $Y$, that is, if $z\in A$ holds precisely when $(z,y)\in B$
for some $y\in Y$. We call such a $y$ a \defn{witness} for $z\in A$. A
set is \defn{coanalytic} if its complement is analytic.

The following lemma will come as no surprise to descriptive set
theorists, and Louveau and Rosendal~\cite[p.~4848]{LouveauRosendal2005}
record the analogous fact for embeddability between countable
structures, where the embedding itself is the witness. For minors, our
witness for $G\mle H$ goes in the opposite direction. It is the map
$f\colon V(H)\to V(G)\cup\{\infty\}$ that sends each vertex of $H$ to the
vertex of $G$ whose branch set contains it, and to a new symbol~$\infty$
if it lies in no branch set. As the lemma does not seem to appear in
print, we include its proof.

\begin{lemma}\label{lem:minoranalytic}
The minor relation $\mle$ is an analytic subset of $X\times X$.
\end{lemma}

\begin{proof}
For $G\mle H$ a witness is a function $f\colon\N\to\N\cup\{\infty\}$,
whose fibre $B_v=f^{-1}(v)$ over $v\in\N$ is the branch set for $v$,
while the fibre over $\infty$ consists of the unused vertices. As
distinct fibres are disjoint, the branch sets are automatically disjoint.
These functions form the space $Y=(\N\cup\{\infty\})^\N$, which with the
product of the discrete topologies is homeomorphic to the Baire space
$\N^\N$, and hence Polish.

Let $M$ be the set of all $(G,H,f)\in X\times X\times Y$ for which the
fibres over $\N$ form a model of $G$ in $H$. We write $u,v$ for vertices
of $G$ and $w,w'$ for vertices of $H$, all of them elements of~$\N$. A
condition such as
$f(w)=v$, $ww'\in E(H)$ or $uv\in E(G)$, or the condition that a given
finite sequence of vertices is a path in $H$ inside $B_v$, depends on
only finitely many coordinates and therefore defines a clopen set. Now
$(G,H,f)$ lies in $M$ if and only if every $v$ has some $w$ with
$f(w)=v$, any two vertices $w,w'$ of the same $B_v$ are joined by a
finite path in $H$ inside $B_v$, and for every edge $uv$ of $G$ some
$w\in B_u$ and $w'\in B_v$ are adjacent in $H$. Since each quantifier in
these conditions ranges over a countable set, namely vertices or finite
sequences of vertices, each condition defines a countable intersection of
countable unions of clopen sets, and so $M$ is Borel. As $G\mle H$ if
and only if $(G,H,f)\in M$ for some $f\in Y$,
the relation $\mle$ is the projection of $M$ to $X\times X$ and hence
analytic.
\end{proof}

\subsection*{Analytic well-quasi-orders}
For a quasi-order $\le$ we write $x\equiv y$ if $x\le y$ and $y\le x$. A
\defn{perfect set} in a Polish space is a nonempty closed set without
isolated points, and a map between subsets of Polish spaces is
\defn{Borel} if preimages of Borel sets are Borel.
A subset of a Polish space has the \defn{Baire property} if it differs
from an open set by a meagre set, that is, by a subset of a countable
union of closed sets with empty interior. Analytic sets have the Baire
property~\cite[Theorem~21.6]{Kechris1995}, and hence so do their
complements~\cite[Proposition~8.22]{Kechris1995}.
To prove Lemma~\ref{lem:analyticwqo} below, we combine a result of
Camerlo, Marcone and Motto Ros with Galvin's partition theorem
for~\ref{it:noperfect} and with the Lusin--Sierpi\'nski theorem
for~\ref{it:aleph1}.

\begin{lemma}[Camerlo, Marcone and Motto Ros {\cite[Lemma~3.17]{CMMR2018}}]\label{lem:cmmr}
Let $\le$ be an analytic well-quasi-order on a Borel subset $B$ of a
Polish space. Then every Borel map from $\mathbb{R}$ to $B$ maps two
distinct reals to equivalent points, and the points of $B$ lie in at most
$\aleph_1$ classes of~$\equiv$.
\end{lemma}

Camerlo, Marcone and Motto Ros state this for standard Borel spaces,
which include the Borel subsets of Polish spaces~\cite[Corollary~13.4]{Kechris1995},
and under the weaker hypothesis that $\le$ has no infinite strictly
descending sequence and no uncountable antichain.

To see the idea of their proof, suppose that a Borel map
$f\colon\mathbb R\to B$ takes distinct reals to inequivalent points.
Setting $x<y$ when $f(x)\le f(y)$ and $x\ne y$ then defines an analytic
well-founded strict partial order on $\mathbb R$. By the boundedness
theorem for analytic well-founded relations~\cite[Theorem~31.1]{Kechris1995}
(a special case of the Kunen--Martin theorem), this order has countable rank,
so some rank level is uncountable. Its image under $f$ is an
uncountable antichain in $B$, a contradiction. The bound on the number
of equivalence classes then follows from a theorem of
Burgess~\cite[Corollary~2]{Burgess1978}, by which every analytic
equivalence relation with more than $\aleph_1$ classes has a perfect set
of pairwise inequivalent points.

\begin{lemma}\label{lem:analyticwqo}
Let $\le$ be an analytic quasi-order on a Polish space $Z$, and let
$Q\subseteq Z$ be a set on which $\le$ is a well-quasi-order.
\begin{enumerate}[label=\textup{(\alph*)},leftmargin=2em]
\item\label{it:noperfect} Every perfect set $P\subseteq Q$ contains a
perfect subset of pairwise equivalent points.
\item\label{it:aleph1} If $Q$ is coanalytic, then the points of $Q$ lie
in at most $\aleph_1$ classes of~$\equiv$.
\end{enumerate}
\end{lemma}

\begin{proof}
For every Borel set $B\subseteq Q$, the restriction of $\le$ to $B$ is an
analytic well-quasi-order on~$B$, so Lemma~\ref{lem:cmmr} applies to
it. For~\ref{it:noperfect}, let $P\subseteq Q$ be a perfect set, and
colour a pair of distinct points of $P$ blue if they are equivalent and
red otherwise. As a closed subset of $Z$, $P$ is itself a Polish
space on which both $\le$ and its inverse are analytic. Hence their
intersection $\equiv$ is analytic as well. As subsets of $P\times P$,
the blue pairs thus form an analytic set and the red pairs a coanalytic
one, so both have the Baire property. Galvin's
theorem~\cite[Theorem~19.7]{Kechris1995} asserts that for any such
colouring of the pairs of distinct points of a nonempty Polish space
without isolated points, there is a monochromatic Cantor set, that is,
one all of whose pairs have the same colour. So $P$ contains a
monochromatic Cantor set~$B$.

It thus suffices to show that $B$ is blue, that is, to find two
distinct equivalent points in $B$.
Fix an enumeration $q_0,q_1,\ldots$ of the rationals, and map each
$x\in\mathbb{R}$ to the sequence in $\cantor$ whose $n$th entry is~$1$
if and only if $q_n<x$. This map is injective, since the rationals are
dense, and Borel, since the sets $\{y\in\cantor:y(n)=1\}$ generate the
Borel $\sigma$-algebra of $\cantor$ and their preimages are the open
intervals $(q_n,\infty)$. Composing it with a homeomorphism from
$\cantor$ onto $B$, we obtain an injective Borel map
from $\mathbb{R}$ to~$B$. By Lemma~\ref{lem:cmmr}, its image contains
two distinct equivalent points.

For~\ref{it:aleph1}, the complement of $Q$ is analytic, and hence by the
Lusin--Sierpi\'nski theorem~\cite[Theorem~25.16]{Kechris1995} the
intersection of $\aleph_1$ Borel sets. Taking complements, we obtain
$Q=\bigcup_{\xi<\omega_1}B_\xi$ with each $B_\xi$ Borel. By
Lemma~\ref{lem:cmmr}, the points of each $B_\xi$ lie in at most
$\aleph_1$ classes of~$\equiv$, and hence so do the points of~$Q$.
\end{proof}

\begin{proof}[Conclusion of the proof]
We apply Lemma~\ref{lem:analyticwqo} to the minor relation on $Z=X$,
which is analytic by Lemma~\ref{lem:minoranalytic} and whose relation $\equiv$ is the
minor-twin relation, and to the set $Q$ of graphs in $X$
that belong to $\Qcl$. For $\Qcl=\Ccl$ this is all of $X$. For
$\Qcl=\Rcl$, the complement of $Q$ consists of the graphs containing a
ray and is analytic, with an injective sequence of successively adjacent
vertices as a witness. For $\Qcl=\Ccl_{\le k}$, the complement of $Q$ is
open, since by the tree-width compactness theorem of Thomas
(see~\cite[Theorem~1.3]{KrizThomas1990} or~\cite[Theorem~9.3.1]{PitzBook})
every graph of tree-width greater than~$k$ has a finite subgraph of
tree-width greater than~$k$, which is fixed by finitely many coordinates.
In all three cases $Q$ is therefore
coanalytic.

Lemma~\ref{lem:analyticwqo}\,\ref{it:noperfect} gives
\ref{it:wqo}$\Rightarrow$\ref{it:perfect} in all three classes.
For \cref{thm:main} this completes the proof of the equivalences, since
\ref{it:perfect} implies~\ref{it:rigid}. For \cref{thm:variants} we
instead use \ref{it:perfect}$\Rightarrow$\ref{it:anti}, which follows
directly from Proposition~\ref{prop:antichain}.
Lemma~\ref{lem:analyticwqo}\,\ref{it:aleph1} gives the upper bound of
$\aleph_1$ minor types and thus, together with Lemma~\ref{lem:trees},
completes the proof of the counting assertions in both theorems.
\end{proof}

\begin{proof}[Proof of Corollary~\ref{cor:treewidth}]
By Thomas's theorem~\cite[(1.4)]{Thomas1989}, the graphs of tree-width
at most~$k$ are well-quasi-ordered by minors. Thus
\ref{it:wqo}--\ref{it:anti} hold within $\Ccl_{\le k}$, and the argument
above gives~\ref{it:perfect} and exactly $\aleph_1$ minor types.

Suppose now that some infinite graph $G$ of tree-width at most~$k$ has
no proper self-model. By Proposition~\ref{prop:leaves} there is an
infinite strictly descending chain of graphs obtained from $G$ by
attaching leaves. Since $k\ge1$, each of these graphs still has tree-width
at most~$k$, contradicting Thomas's theorem. This proves the self-minor
assertion for graphs of arbitrary cardinality and hence, in particular,
\ref{it:self} and~\ref{it:rigid} within $\Ccl_{\le k}$.
\end{proof}

\Needspace{10\baselineskip}
\subsection*{Acknowledgements}
The author is grateful to Philipp L\"ucke for drawing his attention, in
a conversation in 2023 about \cite{KrillPitz2024}, to results on the number of classes of analytic
equivalence relations.

The new results in this paper were obtained and brought together in the
course of mathematical discussions with Gemini~4 Neon and ChatGPT
(GPT-6.3). Both of them, as well as Claude (Opus~5.6), were also used in
revising the exposition.
The author has checked and rewritten the proofs to reflect his own
perspective on the underlying arguments.

\Needspace{8\baselineskip}

\end{document}